\documentclass[11pt,a4paper]{amsart}

\usepackage[T1]{fontenc}
\usepackage{lmodern}
\usepackage[hmargin=22mm,vmargin=19mm]{geometry}
\usepackage{amsmath,amssymb,amsthm}
\usepackage{microtype}
\usepackage{tikz-cd}
\usepackage[hidelinks]{hyperref}

\newtheorem{theorem}{Theorem}[section]
\newtheorem{lemma}[theorem]{Lemma}
\newtheorem{corollary}[theorem]{Corollary}
\theoremstyle{remark}
\newtheorem{remark}[theorem]{Remark}
\numberwithin{equation}{section}

\newcommand{\PP}{\mathbb{P}}
\newcommand{\inlinemath}[1]{\mbox{\ensuremath{#1}}}

\title{Unirationality of del Pezzo surfaces of degree~$2$\\from ramification points}

\author{Constantin Shramov}
\address{\newline
Steklov Mathematical Institute, 8 Gubkina Street, Moscow 119333, Russia
\newline 
National Research University Higher School of Economics, 6 Usacheva Street, Moscow 119048, Russia}
\email{costya.shramov@gmail.com}

\begin{document}
\pagestyle{plain}

\begin{abstract}
Let~\inlinemath{X} be a smooth del Pezzo surface of degree~\inlinemath{2} over a field of characteristic different from~\inlinemath{2}. We prove that~\inlinemath{X} is unirational if the branch quartic of the anticanonical double cover has a rational point that is neither a hyperflex nor fixed by an involution of the quartic. 
\end{abstract}

\maketitle
\thispagestyle{plain}

\section{Introduction}
\label{sec:introduction}

Unirationality question for del Pezzo surfaces is one of the old problems in algebraic geometry. 
It is classically known that a smooth del Pezzo surface of degree~\mbox{$d\geqslant 5$} 
over a field~\inlinemath{\Bbbk} is rational (and in particular unirational) whenever it has a $\Bbbk$-point, see for instance~\mbox{\cite[Theorem~29.4]{Man86}}. 
In degrees~$4$ and~$3$, the existence of a rational point implies unirationality. 
We refer the reader to~\mbox{\cite[Theorems~29.4 and 30.1]{Man86}}, and also 
to~\mbox{\cite{Kol02}} and~\mbox{\cite[Proposition~5.19]{Pie12}}, for detailed constructions.  

For del Pezzo surfaces of degree~$2$, Yu.~I.~Manin gave in~\mbox{\cite[Theorem~29.4]{Man86}} a unirational parameterization starting from a rational point subject to certain generality assumptions. C.~Salgado, D.~Testa, and A.~V\'arilly-Alvarado revised these assumptions and proved the following result.

\begin{theorem}[{\protect\mbox{\protect\cite[Corollary~3.3]{STVA14}}}]
Let~\inlinemath{X} be a smooth del Pezzo surface of degree~\inlinemath{2} over a field~\inlinemath{\Bbbk}. If~\inlinemath{X} has a \inlinemath{\Bbbk}-point outside the ramification divisor of the anticanonical double cover that does not lie on four geometric~\inlinemath{(-1)}-curves, then~\inlinemath{X} is unirational.
\end{theorem}

R.~Gao in~\cite{Gao26} subsequently treated points lying on four geometric~\inlinemath{(-1)}-curves over infinite fields of characteristic different from~\inlinemath{2}. In particular, he proved the following statement.

\begin{theorem}[{\protect\mbox{\protect\cite[Corollary~2]{Gao26}}}]
\label{thm:stva}
Let $X$ be a smooth del Pezzo surface of degree~$2$ over a field~$\Bbbk$ of characteristic different from~$2$. If~$X$ has a $\Bbbk$-point outside the ramification divisor of the anticanonical double cover, then~$X$ is unirational.
\end{theorem}

For del Pezzo surfaces of degree~$1$, much less is known. If the Picard rank of such surface is greater than~$1$ and the characteristic of the base field is different from~$2$, then  unirationality follows from~\mbox{\cite[Theorem~7]{KM17}}. I.~A.~Cheltsov, K.~V.~Loginov, D.~O.~Orlov, and Yu.~G.~Prokhorov constructed examples of unirational del Pezzo surfaces of degree~$1$ with Picard rank~$1$, see~\mbox{\cite{CLOP26}}.

Let $\Bbbk$ be a field of characteristic different from~$2$, and let $\overline{\Bbbk}$ be an algebraic closure of~$\Bbbk$. Let $X$ be a smooth del Pezzo surface of degree $2$ over~$\Bbbk$. The anticanonical morphism~\inlinemath{\pi\colon X\to\PP^2} 
is a double cover branched over a smooth plane quartic~\inlinemath{B}; the ramification curve~\inlinemath{R\subset X} maps isomorphically to~$B$. A point~\inlinemath{q\in B(\overline{\Bbbk})} is called a \emph{hyperflex} if the tangent line to~$B$ at~$q$ meets~$B$ with multiplicity~$4$ at that point.  

Our main result is the following.

\begin{theorem}\label{thm:main}
Let~\inlinemath{X} be a smooth del Pezzo surface of degree~\inlinemath{2} over a field~\inlinemath{\Bbbk} of characteristic different from~\inlinemath{2}, and let $R$ and $B$ be the ramification and branch curves of the anticanonical double cover. Suppose that there exists a point $p\in R(\Bbbk)$, and set~\inlinemath{q=\pi(p)}. Suppose that~\inlinemath{q} is not a hyperflex and is not fixed by any involution of~\inlinemath{B_{\overline{\Bbbk}}}. Then~\inlinemath{X} is unirational.
\end{theorem}

Since the morphism $\pi$ provides an isomorphism of the ramification curve $R$ and the branch curve~$B$, one has the following reformulation of Theorem~\ref{thm:main} which may be more 
convenient to apply.

\begin{corollary}
\label{cor:main} 
Let~\inlinemath{X} be a smooth del Pezzo surface of degree~\inlinemath{2} over a field~\inlinemath{\Bbbk} of characteristic different from~\inlinemath{2}, and let $B$ be the branch curve of the anticanonical double cover. Suppose that there exists a point~\mbox{$q\in B(\Bbbk)$} such that $q$ is not a hyperflex and is not fixed by any involution of~\inlinemath{B_{\overline{\Bbbk}}}. Then~\inlinemath{X} is unirational.
\end{corollary}

The points on a given plane quartic $B$ that have to be avoided in the assumptions of Theorem~\ref{thm:main} and Corollary~\ref{cor:main} form a finite subset, and a general quartic contains no such points at all, see Remark~\ref{rem:finite-obstruction}. 

The idea of the proof of Theorem~\ref{thm:main} is as follows. 
According to the unirationality criterion for del Pezzo surfaces of degree $2$ due to C.~Salgado, D.~Testa, and A.~V\'arilly-Alvarado (see Theorem~\ref{thm:criterion} below), 
it is enough to construct a rational curve inside~$X$ to obtain a unirationality construction.
We may assume that~\inlinemath{\Bbbk} is infinite, since unirationality over finite fields is known by~\mbox{\cite{STVA14}} and~\mbox{\cite{FvL16}}. If the tangent line at $q$ has contact of order~$3$ with~$B$, the inverse image of the tangent line is already a rational curve.
In the case of ordinary tangency, we pull back to~$X$ the pencil of conics having contact of order at least~$4$ with~$B$ at~$q$. Two blowups over $p$ give a genus one fibration with a rational bisection. It turns out that after base change along this bisection, the pullback of the bisection splits into two sections. Using one of them to define the group structure on the fibers,
we double the other one to produce a new rational curve. We show that this new curve is contracted on $X$ (i.e., coincides with one of the two sections we already had at our disposal) precisely when~$q$ is fixed by a geometric involution.  

The paper is organized as follows.  In Section~\ref{sec:pencil}, we construct a genus one fibration from a pencil of osculating conics and describe its rational bisection. In Section~\ref{sec:proof}, we use the group structure on the generic fiber to construct a rational curve on~\inlinemath{X}, analyze the obstruction to this construction, and prove Theorem~\ref{thm:main}.

Throughout the paper, we denote by $\bar{K}$ an algebraic closure of a field $K$.
For a plane curve $B$ and a point $q\in B$, we denote by~$T_q$ the tangent line to~$B$ at~$q$, and by $I_q(B,T_q)$ we denote their local intersection multiplicity at~$q$. In particular, if~\mbox{$I_q(B,T_q)=3$}, then $q$ is an ordinary inflection point,
and if $I_q(B,T_q)=4$, then $q$ is a hyperflex of~$B$.

\medskip
\textbf{AI disclosure.} 
The construction was suggested by ChatGPT-6 Astra. The paper was written by the author, who takes full responsibility for its content.

\section{The pencil of conics}
\label{sec:pencil}

In this section, we construct a genus one fibration from a pencil of conics osculating the branch quartic at a given point. We describe its resolution and the rational bisection arising from the second blowup. 

To start with, let us recall a general fact which allows to check the properties of double covers of curves via the branch points. It is particularly useful over imperfect fields, where a regular curve may be not smooth.

\begin{lemma}[{cf.~\mbox{\cite[Proposition~3.7.3(b)]{Sti09}}}]
\label{lem:double-cover}
Let $K$ be a field of characteristic different from~$2$, and let $Z$ be a smooth geometrically 
irreducible curve over $K$. 
Let~$A$ and~$\Delta$ be effective divisors on~$Z$, where~$\Delta$ is non-zero and geometrically reduced, and set
$$
B_Z=2A+\Delta.
$$
Let $\pi\colon \tilde{Z}\to Z$ be a double cover  
which is given locally on $Z$ as $w^2=b$, where $b=0$ is a local equation of $B_Z$.
Let~$\hat{Z}$ be the normalization of $\tilde{Z}$. Then $\hat{Z}$ is a smooth geometrically irreducible  curve over~$K$, and the induced double cover~\mbox{$\hat{Z}\to Z$} has branch divisor~$\Delta$.
\end{lemma}

\begin{proof}
Locally on~\inlinemath{Z}, the double cover is given by~\inlinemath{w^2=a^2d}, where~\inlinemath{a} and~\inlinemath{d} are local equations of~\inlinemath{A} and~\inlinemath{\Delta}, respectively. At a point of~\inlinemath{\Delta_{\bar K}}, the function~\inlinemath{a^2d} has odd order and hence is not a square in~\inlinemath{\bar K(Z)}. Thus the generic fiber of $\pi$ over~\inlinemath{Z_{\bar K}} is irreducible, and therefore the curve~\inlinemath{\tilde{Z}} is irreducible over $\bar{K}$.

Consider the curve $\hat{Z}$ glued from the local charts given by equations~\inlinemath{z^2=d},  
and the double cover~\mbox{$\sigma\colon \hat{Z}\to Z$}. In particular, we see that $\sigma$ 
is \'etale away from~\inlinemath{\Delta}, and hence $\hat{Z}$ is smooth outside~$\sigma^{-1}(\Delta)$. Furthermore, since~\inlinemath{d} has only simple zeros over~$\bar{K}$, the curve~\inlinemath{\hat{Z}} is smooth also along~$\sigma^{-1}(\Delta)$, and the branch divisor of $\sigma$ coincides with $\Delta$. The natural morphism $\hat{Z}\to \tilde{Z}$ is finite and birational, and hence gives the normalization of $\tilde{Z}$. 
Finally, $\hat{Z}$ is geometrically irreducible, because so is $\tilde{Z}$. 
\end{proof}

Assume the notation of Theorem~\ref{thm:main}. 
For the rest of this section, we suppose that~\inlinemath{I_q(B,T_q)=2}. Let $\mathcal{P}$ be the linear system of conics whose order of tangency with $B$ at $q$ is at least~$4$. In particular, $\mathcal{P}$ contains the double tangent line~\inlinemath{2T_q}. 

\begin{lemma}\label{lem:conics}
The linear system~\inlinemath{\mathcal{P}} is a pencil.
\end{lemma}

\begin{proof}
The linear system~\inlinemath{\mathcal{P}} is identified with the projectivization of~\inlinemath{H^0(B,\mathcal{O}_B(2K_B-4q))}. The Riemann--Roch formula gives
\begin{equation}\label{eq:RR}
h^0(B,\mathcal{O}_B(2K_B-4q))=2+h^0(B,\mathcal{O}_B(4q-K_B)).
\end{equation}
The divisor~\inlinemath{4q-K_B} has degree~\inlinemath{0} and is not linearly equivalent to zero:  indeed, otherwise~\inlinemath{4q} would be cut out on~\inlinemath{B} by a line, which is impossible by the assumption~\inlinemath{I_q(B,T_q)=2}. Hence the last term in~\eqref{eq:RR} vanishes, and~\inlinemath{\dim\mathcal{P}=1}.
\end{proof}

Denote by $\mathcal{P}_X$ the pencil on $X$ which consists of the inverse images of 
the conics from $\mathcal{P}$ with respect to the double cover~\mbox{$\pi\colon X\to\PP^2$}. 
Also, denote $\Lambda=\PP^1$, considered as the 
line parameterizing the pencils $\mathcal{P}$ and $\mathcal{P}_X$ (thus, $\Lambda$ can be identified with the pencil $\mathcal{P}$ or $\mathcal{P}_X$, 
but we keep a separate notation for it to be able to discuss a common parameter space for $\mathcal{P}$ and $\mathcal{P}_X$). 

Now we record the basic properties of the pencil~$\mathcal{P}_X$. 
Let~\inlinemath{C} denote the normalization of the generic member of~$\mathcal{P}_X$;
thus, $C$ is a curve over the field~\inlinemath{K=\Bbbk(\Lambda)}.

\begin{lemma}\label{lem:pencil-properties}
The curve~\inlinemath{C} is a smooth geometrically irreducible curve of genus~\inlinemath{1} over the field $K$
with a structure of a double cover over a generic member of $\mathcal{P}$, and the fiber~\inlinemath{D}
over $q$ with respect to this double cover is a geometrically reduced divisor of degree~\inlinemath{2}.
\end{lemma}

\begin{proof}
Observe that the only geometrically singular member of the pencil~\inlinemath{\mathcal{P}} is~\inlinemath{2T_q}. Indeed, a singular conic is a sum of two lines, each having intersection multiplicity at most~\inlinemath{2} with~\inlinemath{B} at~\inlinemath{q}; contact of order at least~\inlinemath{4} therefore forces both lines to coincide with~\inlinemath{T_q}. So, every other member~\inlinemath{Q\in\mathcal{P}} is smooth and tangent to~\inlinemath{T_q} at~\inlinemath{q}. Thus~\inlinemath{q} is the only base point of the pencil. Since~\inlinemath{I_q(B,2T_q)=4}, the restriction of $\mathcal{P}$ to~\inlinemath{B} has fixed divisor~\inlinemath{4q}.

We claim that for a general member $Q$ of the pencil $\mathcal{P}_{\bar{\Bbbk}}$, one has 
\begin{equation}\label{eq:intersection}
B|_Q=4q+q_1+q_2+q_3+q_4,
\end{equation}
where the four points $q_1,\ldots,q_4$ are pairwise distinct and different from~\inlinemath{q}. 
Indeed, after removing~\inlinemath{4q}, the restricted pencil $\mathcal{P}\vert_B$ has no base points and defines a morphism~\inlinemath{B\to\PP^1} of degree~\inlinemath{4}. This morphism is separable because the characteristic of~$\Bbbk$ is different from~$2$. Its general geometric fiber is therefore reduced and avoids~\inlinemath{q}, which proves~\eqref{eq:intersection}.

Let~\inlinemath{Q_\lambda} be the generic member of $\mathcal{P}$; thus, $Q_\lambda$ is a smooth conic over the field $K$. By a minor abuse of notation, denote the point on $Q_\lambda$ arising from the base point $q$ again by $q$. Write
$$
B|_{Q_\lambda}=4q+\Delta.
$$ 
It follows from~\eqref{eq:intersection} that the divisor~\inlinemath{\Delta_{\bar{K}}} consists of four distinct points, all different from~\inlinemath{q}. Applying Lemma~\ref{lem:double-cover} with~\inlinemath{Z=Q_\lambda} and~\inlinemath{A=2q}, we see that~\inlinemath{C} is smooth and geometrically irreducible over~\inlinemath{K}, and that the double cover~\inlinemath{\sigma\colon C\to Q_\lambda} has branch divisor~\inlinemath{\Delta}. Since~\inlinemath{Q_\lambda} is a smooth conic and~\inlinemath{\deg\Delta=4}, the Riemann--Hurwitz formula gives~\inlinemath{g(C)=1}. 

Finally,~\inlinemath{\sigma} is \'etale over~\inlinemath{q}, so its fiber~\inlinemath{D} over~\inlinemath{q} is geometrically reduced of degree~\inlinemath{2}.
\end{proof}

We now resolve the base points of the pencil $\mathcal{P}_X$ and identify its rational bisection.

\begin{lemma}\label{lem:blowups}
Let~\inlinemath{\beta\colon Y\to X} be the composition
of the blow up of the base point of the pencil~$\mathcal{P}_X$ with the blow up of the base point of the strict transform of $\mathcal{P}_X$. Then the strict transform of~\inlinemath{\mathcal{P}_X} on~$Y$ has no base points. Let~\inlinemath{f\colon Y\to\Lambda\cong\PP^1} denote the resulting morphism. Furthermore, the following assertions hold.
\begin{itemize}
\item[(i)] A (geometric) fiber of $f$ is linearly equivalent to~\inlinemath{-2K_Y}.

\item[(ii)] The generic fiber of~\inlinemath{f} is isomorphic to~\inlinemath{C}.

\item[(iii)] The second exceptional curve~\inlinemath{\Gamma} of $\beta$ is a bisection of $f$, and one has~\inlinemath{\Gamma|_C=D}. 

\item[(iv)] The strict transform~\inlinemath{E} of the first exceptional curve on $Y$ is the only irreducible component of the fiber of $f$  
corresponding to~\inlinemath{2T_q} over $\bar{\Bbbk}$ that meets~\inlinemath{\Gamma}.
\end{itemize}
\end{lemma}

\begin{proof}
All these assertions may be checked after extending the base field to~\inlinemath{\overline{\Bbbk}}. Let~\inlinemath{Q} be a general member of the pencil and set~\inlinemath{\tilde{Q}=\pi^{-1}(Q)}.  
By Lemma~\ref{lem:pencil-properties}, the normalization of~\inlinemath{\tilde{Q}} is unramified over~\inlinemath{q}. Thus~\inlinemath{\tilde{Q}} has two smooth local branches at~\inlinemath{p}, each mapping \'{e}tale to~\inlinemath{Q}. Since~\inlinemath{\pi^*B=2R} and~\inlinemath{I_q(B,Q)=4}, each branch meets~\inlinemath{R} with multiplicity~\inlinemath{2}.  Hence~\inlinemath{\tilde{Q}} has multiplicity~\inlinemath{2} at~\inlinemath{p}, with both branches tangent to~\inlinemath{R}.

Blow up~\inlinemath{p}, and denote the exceptional curve and the strict transform of~\inlinemath{R} by~\inlinemath{E_1} and~\inlinemath{R_1}, respectively. The two smooth branches of $\tilde{Q}$ both pass through~\inlinemath{p_1=R_1\cap E_1}, so the strict transform
of $\tilde{Q}$ has multiplicity~\inlinemath{2} at $p_1$. Blow up~\inlinemath{p_1} as well. The strict transform of a general member of the pencil $\mathcal{P}_X$ on $Y$ has self-intersection
\[
(-2K_X)^2-2^2-2^2=8-4-4=0.
\]
Since the pencil $\mathcal{P}_X$ has no fixed components, this excludes any further base points. This gives us the morphism $f\colon Y\to\Lambda$. Computing the canonical divisor of $Y$, we see that the fiber of $f$ is linearly equivalent to~\inlinemath{-2K_Y}.

The generic fiber of $f$ has arithmetic genus~\inlinemath{1}, so it coincides with its smooth genus one normalization~\inlinemath{C}. We have~\inlinemath{(-2K_Y)\cdot\Gamma=2}, so~\inlinemath{\Gamma} is a bisection of $f$. The intersection of $\Gamma$ with~\inlinemath{C} corresponds to the two branches of the generic member of $\mathcal{P}_X$ at~\inlinemath{p}, and therefore equals~\inlinemath{D}.

Finally, let~\inlinemath{F} be the fiber of $f$ corresponding to~\inlinemath{2T_q}. Since~\inlinemath{T_q} is tangent to~\inlinemath{B} at~\inlinemath{q}, the divisor~\inlinemath{\pi^*T_q} is singular at~\inlinemath{p}. Thus the coefficient of~\inlinemath{E} in~\inlinemath{F} is
$$
2\operatorname{mult}_p(\pi^*T_q)-2\geqslant 2.
$$
Since $\Gamma^2=-1$, $E\cdot\Gamma=1$, and~\inlinemath{F\cdot\Gamma=2}, no other irreducible component of~\inlinemath{F_{\bar{\Bbbk}}} meets~\inlinemath{\Gamma}.
\end{proof}

The geometry of our construction is summarized by the following diagram: 
\begin{equation}\label{eq:diagram}
\begin{tikzcd}[column sep=large,row sep=large]
\Gamma\cong\PP^1 \arrow[r,hook] \arrow[dr,"\deg f|_\Gamma=2"'] & Y \arrow[r,"\beta"] \arrow[d,"f"] & X\arrow[r,"\pi"] & \PP^2\ar[lld,dashed] \\
& \Lambda\cong \PP^1 & & 
\end{tikzcd}
\end{equation}
A general point of the curve~\inlinemath{\Gamma} parameterizes a pair which consist of a conic $Q\in\mathcal{P}$ together with a choice of one of the two branches of~$\pi^{-1}(Q)$ at~\inlinemath{p}. The two branch points of the double cover~\mbox{$f\vert_\Gamma\colon \Gamma\to\Lambda$} 
correspond to the double line $2T_q$ and the unique conic in $\mathcal{P}$ whose contact order with~$B$ at~$q$ is greater than~$4$.

We will also need the following property for birational selfmaps of $Y$ preserving the 
fibration~$f$.

\begin{lemma}\label{lem:regularity}
Every birational selfmap of~\inlinemath{Y} over~\inlinemath{\PP^1} is an automorphism.
\end{lemma}

\begin{proof}
By Lemma~\ref{lem:blowups}, the fiber of $f$ is linearly equivalent to~\inlinemath{-2K_Y}, so every vertical curve has zero intersection with~\inlinemath{K_Y}. By adjunction, no fiber contains a~\inlinemath{(-1)}-curve. Thus~\inlinemath{f} is relatively minimal.
Also, we know from Lemma~\ref{lem:pencil-properties} that the generic fiber of~$f$ is a smooth geometrically irreducible curve of genus~\inlinemath{1}. So, by the uniqueness of the relatively minimal model, any fiberwise birational selfmap extends uniquely to an automorphism of~\inlinemath{Y}.
\end{proof}

\section{Rational curve}
\label{sec:proof}

In this section, we use the rational bisection $\Gamma$ of the genus one fibration $f$ to construct another rational bisection, and characterize when this construction is obstructed by an involution. 
Then we collect everything together and prove Theorem~\ref{thm:main}.

\begin{lemma}\label{lem:obstruction}
Suppose that~\inlinemath{I_q(B,T_q)=2}, and 
assume the notation of diagram~\eqref{eq:diagram}. Put
$$
K=\Bbbk(\Lambda)\cong \Bbbk(\PP^1)
$$
and~\inlinemath{K'=\Bbbk(\Gamma)}, and let~\inlinemath{C} and~\inlinemath{D} be as in Lemma~\ref{lem:pencil-properties}. Then 
$$
D_{K'}=O_++O_-
$$
for distinct points~\inlinemath{O_+,O_-\in C(K')}. 
Choose~\inlinemath{O_+} as the origin of the group law on $C_{K'}$, and set
\begin{equation}\label{eq:residual}
S=2O_-. 
\end{equation}
Then~\inlinemath{S\ne O_-}.
Moreover, the point $S$ in~\eqref{eq:residual} satisfies~\inlinemath{S=O_+} on the generic fiber if and only if~\inlinemath{q} is fixed by an involution of~\inlinemath{B_{\overline{\Bbbk}}}.
\end{lemma}

\begin{proof}
By Lemma~\ref{lem:blowups}, we have~\inlinemath{D=\Gamma|_C}, and 
by Lemma~\ref{lem:pencil-properties} the divisor $D$ is geometrically reduced. 
Hence~\inlinemath{K'/K} is a (separable) field extension of degree~\inlinemath{2}.
This implies the first assertion of the lemma. 
To prove the remaining assertions, we may extend the constant field to~\inlinemath{\overline{\Bbbk}}. 
By construction, formula~\eqref{eq:residual} is equivalent to 
\begin{equation}\label{eq:residual-geometric}
S+O_+\sim 2O_-.
\end{equation}
Hence, if $S=O_-$, we obtain $O_+\sim O_-$, which gives a contradiction.  

To prove the last assertion of the lemma, suppose first that~\inlinemath{S=O_+}. Equation~\eqref{eq:residual-geometric} gives
$$
2O_+\sim 2O_-.
$$
The two involutions~\inlinemath{t\mapsto[2O_+-t]} and~\inlinemath{t\mapsto[2O_- - t]} on~\inlinemath{C_{K'}} therefore coincide. The non-trivial automorphism of the field extension~\inlinemath{K'/K} exchanges~\inlinemath{O_+} and~\inlinemath{O_-}, 
and hence commutes with the latter involution. Therefore, the involution descends to an involution~\inlinemath{j} of the curve~$C$ over~$K$.

The involution~\inlinemath{j} defines a birational selfmap of~\inlinemath{Y} over $\Lambda$. By Lemma~\ref{lem:regularity}, this selfmap is an automorphism. Since~\inlinemath{j} fixes both points of~\inlinemath{D}, the restriction of~\inlinemath{j} to~\inlinemath{\Gamma} is the identity. The involution~\inlinemath{j} preserves the fibers of $f$, in particular the fiber corresponding to~\inlinemath{2T_q}, because this is the only non-reduced fiber of~$f$. By Lemma~\ref{lem:blowups}, the curve~\inlinemath{E} is the only component of this fiber meeting~\inlinemath{\Gamma}. Hence~\inlinemath{j} preserves~\inlinemath{E} as well and descends via~\inlinemath{\beta} to an automorphism $j_X$ of~\inlinemath{X} fixing~\inlinemath{p}. 
Observe that the automorphism $j_X$ is non-trivial and differs from the Geiser involution 
of~$X$, which exchanges the two points of~\inlinemath{D}. It therefore induces a non-trivial involution of~\inlinemath{B} fixing~\inlinemath{q}. 

Conversely, suppose that there exists an involution~\inlinemath{\iota} of~\inlinemath{B} fixing~\inlinemath{q}. Since the embedding of $B$ into $\PP^2$ is given by the canonical linear system, $\iota$ extends to an involution $\iota_{\PP^2}$ of $\PP^2$.
Since the characteristic of $\Bbbk$ is different from $2$, the involution $\iota_{\PP^2}$ 
fixes pointwise some line $\ell$ and an isolated point $q_\iota$ on $\PP^2$. 
The intersection of $\ell$ with $B$ is transversal, because $\iota$ acts faithfully in Zariski tangent spaces to $B$ at the fixed points. 
In particular, we have $|\ell\cap B|=4$. Thus it follows from Riemann--Hurwitz formula that $q_\iota\not\in B$, and so one has~\inlinemath{q\in\ell} (cf.~\mbox{\cite[Lemma~6.5.1(i)]{Dol12}}).

Since the involution $\iota_{\PP^2}$ preserves $B$ and $q$, it also preserves the pencil~\inlinemath{\mathcal{P}}. No member of $\mathcal{P}$ can contain~\inlinemath{\ell}, because a reducible conic containing $\ell$ has intersection multiplicity at most~\inlinemath{1+2=3} with~\inlinemath{B} at~\inlinemath{q}. Since~\inlinemath{\iota_{\PP^2}} fixes~\inlinemath{\ell} pointwise,  
any member of $\mathcal{P}$ has the same intersection with $\ell$ as its image under $\iota_{\PP^2}$. This implies that every conic in $\mathcal{P}$ is $\iota_{\PP^2}$-invariant.

Now, there are two lifts of~\inlinemath{\iota_{\PP^2}} to~\inlinemath{X}, and these lifts  differ by the Geiser involution, which exchanges~\inlinemath{O_+} and~\inlinemath{O_-}. Choose the lift~\inlinemath{j_X} fixing both of these points. Thus, $j_X^2$ is either the identity or the Geiser involution. The latter is impossible, because~\inlinemath{j_X^2} fixes~\inlinemath{O_+} and~\inlinemath{O_-}. Hence~\inlinemath{j_X} induces an involution  $j'$ of~\inlinemath{C_{K'}}, which is non-trivial because its action on the generic conic in $\mathcal{P}$ is non-trivial. We know that $j'$ preserves $O_+$, and therefore it coincides with the involution~\inlinemath{t\mapsto[2O_+-t]}, i.e. with the inversion in the group law on $C_{K'}$ defined by the choice of $O_+$ for the origin. 
Since $j'$ fixes~\inlinemath{O_-}, we obtain~\inlinemath{2O_-\sim 2O_+}, and equation~\eqref{eq:residual-geometric} gives~\inlinemath{S=O_+}.
\end{proof}

To handle finite fields, we use the following theorem.

\begin{theorem}[{\protect\mbox{\protect\cite[Theorem~1.1]{STVA14}, \protect\cite[Theorem~1.1]{FvL16}}}]\label{thm:finite}
Every smooth del Pezzo surface of degree~\inlinemath{2} over a finite field is unirational. 
\end{theorem}

We also recall the rational curve criterion for unirationality.

\begin{theorem}[{\protect\mbox{\protect\cite[Theorem~3.2]{STVA14}}}]\label{thm:criterion}
Let~\inlinemath{S} be a smooth del Pezzo surface of degree~\inlinemath{2} over a field~\inlinemath{\Bbbk} of characteristic different from~\inlinemath{2}. If there exists a non-constant morphism~\inlinemath{\PP^1\to S} defined over $\Bbbk$, then~\inlinemath{S} is unirational.
\end{theorem}

Now we are ready to prove our main result.

\begin{proof}[Proof of Theorem~\ref{thm:main}]
If~\inlinemath{\Bbbk} is finite, the assertion follows from Theorem~\ref{thm:finite}. Thus we may assume that~\inlinemath{\Bbbk} is infinite.

Since~\inlinemath{q} is not a hyperflex, the intersection multiplicity~\inlinemath{I_q(B,T_q)} is either~\inlinemath{2} or~\inlinemath{3}. Suppose first that~\inlinemath{I_q(B,T_q)=3}. 
Then
$$
B|_{T_q}=3q+r
$$
for some~\inlinemath{\Bbbk}-point~\inlinemath{r\ne q}. Applying Lemma~\ref{lem:double-cover} with~\inlinemath{Z=T_q},~\inlinemath{A=q}, and~\inlinemath{\Delta=q+r}, we see that the normalization of~\inlinemath{\pi^{-1}(T_q)} is a smooth geometrically irreducible curve admitting a double cover of~\inlinemath{T_q} branched precisely at~\inlinemath{q} and~\inlinemath{r}. By the Riemann--Hurwitz formula, this curve has genus~\inlinemath{0}. Since the characteristic of $\Bbbk$ is different from $2$, the unique ramification point  over~\inlinemath{q} is a~\inlinemath{\Bbbk}-point, and so the normalization is isomorphic to~\inlinemath{\PP^1}. Its morphism to~\inlinemath{X} gives the required morphism~~\inlinemath{\rho\colon\PP^1\to X}.

Suppose that~\inlinemath{I_q(B,T_q)=2}. 
By Lemma~\ref{lem:obstruction}, the point~\inlinemath{S} of~\eqref{eq:residual} is distinct from~\inlinemath{O_+} and~\inlinemath{O_-}. Thus, the closure of the point $S$ in $Y$ 
is a rational curve which is not contracted on $X$. 
In other words, we obtain a non-constant rational map $\PP^1\dasharrow X$, which extends to a morphism~\inlinemath{\rho\colon\PP^1\to X}.

In both cases, Theorem~\ref{thm:criterion} now implies that~\inlinemath{X} is unirational.
\end{proof}

\begin{remark}\label{rem:finite-obstruction} 
Recall that the automorphism group of a smooth plane quartic is finite. Hence the fixed points of all involutions on such a curve form a finite set. Also, there are at most~$28$ hyperflexes on a given smooth plane quartic over a field of characteristic different from~$2$, cf.~\mbox{\cite[\S6.1.1]{Dol12}}. Moreover, a general quartic curve has neither non-trivial automorphisms, nor hyperflexes. 
\end{remark}

\end{document}